\documentclass{amsart}
\usepackage{amsmath,amsfonts,amssymb}

\newtheorem{theorem}{Theorem}[section]
\newtheorem{lemma}[theorem]{Lemma}
\newtheorem{cor}[theorem]{Corollary}

\theoremstyle{remark}
\newtheorem{remark}[theorem]{Remark}

\numberwithin{equation}{section}

\begin{document}

\title[Finite-Interval Hardy Inequalities for $p>1$]{Bounds and Almost Extremisers for the Finite-Interval Hardy Inequality for all $p>1$}

\author[Ivan Gadjev]{Ivan Gadjev}
\address{Department of Mathematics and Informatics, University of Sofia, 5 James Bourchier Blvd., 1164 Sofia, Bulgaria}
\email{gadjev@fmi.uni-sofia.bg}


\begin{abstract}
We study the best constant $d(a,b)$ in the finite-interval Hardy inequality
\[
\int_a^b\left(\frac{1}{x}\int_a^xf(t)\,dt\right)^p\,dx\leq
d(a,b)\,\int_a^b [f(x)]^p\,dx, \qquad 0 < a < b < \infty.
\]
For every fixed $p>1$, we give a unified description of the known estimates
and almost extremal profile. In the range $1<p<2$, we establish a lower bound
with a quadratic logarithmic deficit, a matching upper bound for sufficiently
long intervals, and two-sided estimates of the correct power order for short
intervals. For $p>2$, the corresponding logarithmic-deficit bounds are
taken from the previously established result in \cite{IG}, and for $p=2$
they follow from the exact formula of \cite{DGM}. Consequently,
for every fixed $p>1$, the difference between the classical Hardy constant
and the finite-interval sharp constant is bounded above and below by positive
multiples of $\ln^{-2}(b/a)$ for sufficiently large $b/a$.
\end{abstract}

\maketitle

%==================================================================
\section{Introduction and statement of the results}
%==================================================================

A cornerstone of modern analysis is the classical Hardy inequality, established in its discrete and continuous forms by G.~H.~Hardy in the 1920s \cite{H1919, H1920, H1925}. For any exponent $p > 1$, the integral version states that
\begin{equation}\label{eq01}
\int_0^\infty\left(\frac{1}{x}\int_0^xf(t)\,dt\right)^p\,dx\leq
\left(\frac{p}{p-1}\right)^{p}\,\int_0^\infty f^p(x)\,dx
\end{equation}
for every non-negative function $f \in L^p(0,\infty)$. The constant
$q^p$, where $q=p/(p-1)$, is sharp, although equality is not attained by
a nonzero function. The discrete theory is closely related, but it is not
needed in the arguments below.

On a finite interval the optimal constant is strictly smaller than $q^p$.
We study the sharp constant $d(a,b)$ in
\begin{equation}\label{eqI15}
\int_a^b\left(\frac{1}{x}\int_a^xf(t)\,dt\right)^p\,dx\leq
 d(a,b)\int_a^b [f(x)]^p\,dx, \qquad f\geq0,\quad f\in L^p[a,b],
\end{equation}
where $0<a<b<\infty$. Determining its exact value or sharp asymptotic
expansion, together with the extremisers, is a natural problem in the
theory of Hardy-type inequalities; see, for instance,
\cite{HW1, HW2, Wilf, Wilf2, Pec, FS, DIGR, Tom, Tal, Muc} and the
monographs \cite{KMP2007, KPS2017}.

In the general weighted theory of Hardy operators (see \cite{KMP2007, KPS2017}), the sharp constant $d(a,b)$ in \eqref{eqI15} for $p>1$ is bracketed by
\[
\frac{1}{p-1}B\le d(a,b) \le \left(\frac{p}{p-1} \right)^p B, \qquad
B=\sup_{a<x<b} \left\{(x-a)^{p-1}\left(x^{1-p}-b^{1-p} \right)\right\}.
\]
Although the upper bound captures the limiting value $\left(\frac{p}{p-1}\right)^p$ as the logarithmic length $\ln(b/a)$ grows without bound, it is too coarse to reveal the speed at which $d(a,b)$ approaches this limit.

A complete spectral resolution for the Hilbert space case $p=2$ was achieved in \cite{DGM}, where both the exact constant and the unique extremal function were found explicitly.

\begin{theorem}[\cite{DGM}]\label{th01}
Let $0<a<b<\infty$. For every $f \in L^2[a,b]$, the sharp inequality
\begin{equation}\label{MR01}
\int_a^b\left(\frac{1}{x}\int_a^xf(t)\,dt\right)^2 dx\leq
\frac{4}{1+4\alpha^2}\,\int_a^bf^2(x)\, dx
\end{equation}
holds, where $\alpha$ is the unique root of $\tan\left(\alpha\ln\frac{b}{a}\right)+2\alpha=0$ in $\left(\frac{\pi}{2\ln(b/a)},\frac{\pi}{\ln(b/a)}\right)$. Equality in \eqref{MR01} is realized by
\[
f_{a,b}(x)=x^{-1/2}\left(2\alpha\cos\left(\alpha\ln \frac{x}{a}\right)+\sin\left(\alpha\ln \frac{x}{a}\right) \right).
\]
\end{theorem}

Extensions of Theorem \ref{th01} to power-weighted settings and multi-dimensional spherical shells were recently obtained by F.~Gesztesy and M.~M.~H.~Pang \cite{GP}.

For $p \neq 2$, the Euler--Lagrange equation associated with
\eqref{eqI15} becomes nonlinear, making closed-form expressions for
$d(a,b)$ inaccessible. The estimates for $p\geq2$ were established in
\cite{IG}; the purpose of the present paper is to complete the picture in
the range $1<p<2$ and to state the resulting bounds in a unified form for
all $p>1$.

\begin{theorem}\label{th1}
Let $1<p<\infty$ and $0<a<b<\infty$. Put
\[
q=\frac{p}{p-1},\qquad L=\ln\frac ba.
\]
There are positive constants $c_1(p)$, $c_2^{<}(p)$ (for $1<p<2$), and $c_2^{\geq}(p)$ (for $p\geq2$) such that the following
estimates hold.

\smallskip
\noindent
\textup{(i) The lower bound.} For every $p>1$ and every $L>0$,
\begin{equation}\label{MR1}
q^p\left(1-\frac{c_1(p)}{L^2}\right)\leq d(a,b).
\end{equation}

\smallskip
\noindent
\textup{(ii) The upper bound for $p\geq2$.} If $p\geq2$, then
\begin{equation}\label{MR2}
d(a,b)\leq q^p\left(1+\frac{c_2^{\geq}(p)}{L^2}\right)^{-1}.
\end{equation}

\smallskip
\noindent
\textup{(iii) The upper bound for $1<p<2$.} For each $1<p<2$, there is
$L_0(p)>0$ such that
\begin{equation}\label{MR1upper}
d(a,b)\leq
\begin{cases}
\displaystyle \frac{1}{p}\left(\frac{b-a}{a}\right)^p,
&0<L<L_0(p),\\[1.1ex]
\displaystyle q^p\left(1+\frac{c_2^{<}(p)}{L^2}\right)^{-1},
&L\geq L_0(p).
\end{cases}
\end{equation}
One may take
\[
L_0(p)=q\sqrt{2-p}\,\arctan\frac1p,
\qquad
c_2^{<}(p)=\frac{pq}{2}\arctan^2\frac1p
\]
in the second line of \textup{(iii)}.

\smallskip
\noindent
\textup{(iv) Almost extremality.} Let $\alpha$ be the unique solution of
\[
\tan(\alpha L)+\alpha q=0
\quad\text{in}\quad
\left(\frac{\pi}{2L},\frac{\pi}{L}\right).
\]
Then
\[
f^*(x)=x^{-1/p}\big(\alpha q\cos(\alpha\ln(x/a))
                    +\sin(\alpha\ln(x/a))\big)
\]
is an almost extremal function: with the same constant $c_1(p)$, enlarged
if necessary, it satisfies
\begin{equation}\label{eq:almost_extremal}
\int_a^b\left(\frac1x\int_a^x f^*(t)\,dt\right)^p dx
\geq q^p\left(1-\frac{c_1(p)}{L^2}\right)
       \int_a^b [f^*(x)]^p\,dx.
\end{equation}
For $p>2$, assertions \textup{(i)}, \textup{(ii)}, and
\textup{(iv)} are the estimates of \cite{IG}. The endpoint case
$p=2$ follows separately from the exact formula in
Theorem~\ref{th01}. Since $\alpha>\pi/(2L)$, we have
\[
 d(a,b)=\frac{4}{1+4\alpha^2}
 <4\left(1+\frac{\pi^2}{L^2}\right)^{-1},
\]
so one may (and we shall) take
\[
 c_2^{\geq}(2)=\pi^2
\]
in \textup{(ii)}. Since $\alpha<\pi/L$, we also have
$$d(a,b)\geq4(1-4\alpha^2)\geq4(1-4\pi^2/L^2),$$ which gives \textup{(i)}
with $c_1(2)=4\pi^2$; and for $p=2$ the function $f^*$ coincides with the
extremal function $f_{a,b}$ of Theorem~\ref{th01}, so \textup{(iv)} holds
with equality in place of the inequality for $d(a,b)$.
For $1<p<2$, assertions \textup{(i)}, \textup{(iii)}, and \textup{(iv)} are
proved in Sections~2 and~3; assertion \textup{(ii)} concerns only $p\geq2$.
\end{theorem}

\begin{cor}\label{cor_all_p}
For every fixed $p>1$, there exist constants $A(p),B(p)>0$ and
$L_*(p)>0$ such that, whenever $L=\ln(b/a)\geq L_*(p)$,
\[
\frac{A(p)}{L^2}\leq q^p-d(a,b)\leq\frac{B(p)}{L^2}.
\]
Furthermore, for every $b>0$, the sharp constant $d(b)$ in the Hardy
inequality on $(0,b)$,
\[
\int_0^b\left(\frac1x\int_0^x f(t)\,dt\right)^p dx
\leq d(b)\int_0^b[f(x)]^p dx,\qquad f\geq0,\quad f\in L^p(0,b),
\]
is
\[
d(b)=\left(\frac{p}{p-1}\right)^p,
\]
and equality holds if and only if $f=0$ almost everywhere.
\end{cor}

\begin{proof}
By Theorem~\ref{th1}(i), 
\[
q^p-d(a,b)\leq \frac{q^pc_1(p)}{L^2}.
\]
 Let
$c_2=c_2^{\geq}(p)$ if $p\geq2$ and $c_2=c_2^{<}(p)$ if $1<p<2$, and put
$L_*(p)=\max\{L_0(p),\sqrt{c_2}\}$ (with $L_0(p)=0$ for $p\geq2$). For
$L\geq L_*(p)$, assertions (ii) and (iii) give
\[
q^p-d(a,b)\geq q^p\left(1-\Big(1+\frac{c_2}{L^2}\Big)^{-1}\right)
=\frac{q^pc_2}{L^2+c_2}\geq\frac{q^pc_2}{2L^2}.
\]
This proves the first assertion.

Extending $f$ by zero to $(0,\infty)$ and applying \eqref{eq01} gives
$d(b)\leq q^p$. Conversely, if $0<a<b$ and $f$ vanishes on $(0,a)$, then
the left-hand side of the inequality on $(0,b)$ coincides with the
left-hand side of \eqref{eqI15}; hence 
\[
d(b)\geq d(a,b)\geq
q^p\big(1-c_1(p)/\ln^2(b/a)\big),
\]
 and letting $a\to0^+$ gives
$d(b)\geq q^p$. Thus $d(b)=q^p$. Finally, suppose that equality holds for
some $f\geq0$ with $f\not\equiv0$, and extend $f$ by zero to $(0,\infty)$.
Since $\int_0^bf>0$,
\begin{align*}
\int_0^\infty\left(\frac1x\int_0^x f(t)\,dt\right)^p dx
&=q^p\int_0^b f^p(x)\,dx+\left(\int_0^b f(t)\,dt\right)^p\int_b^\infty\frac{dx}{x^p}\\
&>q^p\int_0^\infty f^p(x)\,dx,
\end{align*}
which contradicts \eqref{eq01}. Hence $f=0$ almost everywhere.
\end{proof}

\begin{cor}[Two-sided short-interval estimate]\label{cor_short}
Let $h=(b-a)/a$. For every $p>1$,
\[
\frac{h^p}{(p+1)(1+h)^p}\leq d(a,b)\leq\frac{h^p}{p}.
\]
Consequently,
\[
d(a,b)\asymp_p \left(\frac{b-a}{a}\right)^p
\qquad\text{as } b/a\to1^+.
\]
\end{cor}

\begin{proof}
By scaling it is enough to take $a=1$ and $b=1+h$. For the lower bound,
use the admissible test function $f\equiv1$:
\[
d(1,1+h)\geq\frac1h\int_0^h\left(\frac{s}{1+s}\right)^p ds
\geq\frac1{h(1+h)^p}\int_0^h s^p ds
=\frac{h^p}{(p+1)(1+h)^p}.
\]
For the upper bound, H\"older's inequality and Tonelli's theorem give
\[
\begin{aligned}
\int_1^{1+h}\left(\frac1x\int_1^x f(t)\,dt\right)^pdx
&\leq\int_1^{1+h}f(t)^p\int_t^{1+h}x^{-p}(x-1)^{p-1}dx\,dt\\
&\leq\frac{h^p}{p}\int_1^{1+h}f(t)^pdt,
\end{aligned}
\]
where we used $x^{-p}\leq1$ and $x-1\leq h$. This proves the claim.
\end{proof}

In Sections~2 and~3, we prove the estimates in Theorem~\ref{th1}
for $1<p<2$. The results for $p\geq2$ are quoted from \cite{IG}.
Throughout the paper,
$c=c(p)$ denotes a positive constant depending solely on $p$, whose value
may change from one occurrence to another, and $\mathcal{O}(f)$ stands for
a quantity bounded in absolute value by $c(p)|f|$.

The remainder of the paper is structured as follows. In Section~2, we prove
the upper estimates in Theorem~\ref{th1}, using a differential inequality
for long intervals and a direct H\"older estimate for short intervals.
Section~3 is devoted to the matching lower bound, established via a
boundary-layer decomposition of the Rayleigh--Hardy quotient for $f^*$.

%==================================================================
\section{Proof of the upper bound in Theorem \ref{th1} for $1<p<2$}
%==================================================================
By the change of variables $t = a\tau$ and $x = a\xi$, it suffices to prove the upper bound in \eqref{MR1upper} on the interval $(1,b)$ with $b > 1$. Set $L = \ln b > 0$ and $q=\frac{p}{p-1} > 2$. For any non-negative function $f \in L^p(1,b)$ and any continuous function $g(x) > 0$ on $[1,b]$, H\"older's inequality yields
\[
\left(\int _{1}^{x}f(t)\,dt\right)^{p}\le \left(\int _{1}^{x}g^{q}(t)\,dt\right)^{p/q}\left(\int _{1}^{x}\frac{f^{p}(t)}{g^{p}(t)}\,dt\right),\qquad 1<x<b.
\]
Multiplying both sides by $x^{-p}$, integrating from $1$ to $b$, and applying Tonelli's theorem to interchange the order of integration on the right-hand side, we obtain
\begin{align*}
\int_1^b\left(\frac{1}{x}\int_1^x f(t)\,dt \right)^p dx \le
\int_1^b\left[\frac{1}{g^p(t)}\int_t^b\left(\int_1^x g^q(u)\,du \right)^{p/q}\frac{dx}{x^p} \right]f^p(t)\,dt.
\end{align*}
Setting $M(g,t) = g^{-p}(t)M^*(g,t)$, where
\[
M^{*}(g,t)=\int _{t}^{b}\left(\int _{1}^{x}g^{q}(u)\,du\right)^{p/q}\frac{dx}{x^{p}},
\]
it follows immediately that
\begin{equation}\label{eq:upper_general}
d(1,b) \le \sup_{1 < t < b} M(g,t)
\end{equation}
for every positive continuous function $g$ on $[1,b]$.
\begin{remark}
Choosing $g(x) = x^{-1/(pq)}$ in \eqref{eq:upper_general} recovers the classical Hardy constant:
\[
\int _{1}^{x}g^{q}(u)\,du=qx^{1/q}-q<qx^{1/q},
\]
and hence for every $1 < t < b$,
\[
M^{*}(g,t)<\int _{t}^{b}\left(qx^{1/q}\right)^{p/q}\frac{dx}{x^{p}}=q^{p}\left(t^{-1/q}-b^{-1/q}\right)<q^{p}t^{-1/q}=q^{p}g^{p}(t),
\]
which gives $d(1,b) \le q^p = \left(\frac{p}{p-1}\right)^p$.
\end{remark}
Now we consider the function $g(x)$ defined in \eqref{eq200} below with $\alpha = \frac{1}{\ln b}\arctan\frac{1}{p}$. Note that for $x \in [1,b]$ we have
\(\alpha \ln x\in [0,\arctan (1/p)]\subset [0,\pi /4),\)
so $g$ is strictly positive and continuous on $[1,b]$. Direct integration gives
\begin{align*}
\int_1^x g^q(u)\,du &= \frac{q}{1+\alpha^2q^2}\left[x^{1/q}\big(\cos(\alpha\ln x)+\alpha q\sin(\alpha\ln x)\big) - 1\right] \\
&< \frac{qx^{1/q}}{1+\alpha^2q^2}\big(\cos(\alpha\ln x)+\alpha q\sin(\alpha\ln x)\big),
\end{align*}
and therefore, for every $1 < t < b$,
\[
M^{*}(g,t)<q^{p/q}\int _{t}^{b}\left(\frac{\cos (\alpha \ln x)+\alpha q\sin (\alpha \ln x)}{1+\alpha ^{2}q^{2}}\right)^{p/q}\frac{dx}{x^{1+1/q}}.
\]
Let 
\[
L_0 = L_0(p) := q\sqrt{2-p}\,\arctan\frac{1}{p}, 
\]
so that for all $L \ge L_0$ we have $\alpha^2 q^2 \le \frac{1}{2-p}$. For $L \ge L_0$, applying \eqref{eqI31} from the remark below and using $g^p(b) > 0$, we obtain for every $1 < t < b$
\[
M^{*}(g,t)<-q^{p}\left(1+\frac{\tilde{c}_{2}}{\ln ^{2}b}\right)^{-1}
\int _{t}^{b}\left(g^{p}(x)\right)^{\prime }dx<q^{p}
\left(1+\frac{\tilde{c}_{2}}{\ln ^{2}b}\right)^{-1}g^{p}(t),
\]
where $\tilde{c}_2 = \frac{pq}{2}\arctan^2\frac{1}{p}$. Hence, by \eqref{eq:upper_general},
\[
d(1,b)\le \sup _{1<t<b}M(g,t)\le \left(\frac{p}{p-1}\right)^{p}\left(1+\frac{\tilde{c}_{2}}{\ln ^{2}b}\right)^{-1}
\]
for all $b \ge e^{L_0}$. For short intervals we use a direct estimate. By H\"older's inequality,
\[
\left(\int_1^x f(t)\,dt\right)^p
\le (x-1)^{p-1}\int_1^x f(t)^p\,dt.
\]
Consequently, by Tonelli's theorem and $x^{-p}\le1$,
\begin{align*}
\int_1^b\left(\frac1x\int_1^x f(t)\,dt\right)^p dx
&\le \int_1^b f(t)^p\left(\int_t^b x^{-p}(x-1)^{p-1}\,dx\right)dt\\
&\le \frac{(b-1)^p}{p}\int_1^b f(t)^p\,dt.
\end{align*}
Thus $d(1,b)\le (b-1)^p/p$ for every $b>1$. Combining this estimate for $1<b<e^{L_0}$ with the preceding estimate for $b\ge e^{L_0}$, and returning to $(a,b)$ by scaling, proves \eqref{MR1upper} with $c_2^{<}(p)=\tilde c_2$.

\medskip

\begin{lemma} \label{lem21}
Let $b>1$, $1<p< 2$, $q=\frac{p}{p-1}$, and
\begin{equation}\label{eq200}
g(x)=\frac{1}{x^{1/(pq)}}\left(\cos(\alpha\ln x) \right)^{1/q},
\end{equation}
where $\alpha=\frac{1}{\ln b}\arctan\frac{1}{p}$. If $\alpha^2 q^2 \le \frac{1}{2-p}$, then for all $1\le x\le b$ the inequality
\begin{equation}\label{eqI3}
\left(\frac{\cos(\alpha\ln x)+\alpha q\sin(\alpha\ln x)}{1+\alpha^2q^2} \right)^{p/q}\le
-q\left(1+\frac{pq}{2}\alpha^2 \right)^{-1}x^{1+1/q}\left[(g(x))^p \right]'
\end{equation}
holds.
\end{lemma}
\begin{proof}
Since $g^p(x) = x^{-1/q}(\cos(\alpha\ln x))^{p/q}$, direct differentiation yields
\begin{align*}
-qx^{1+1/q}\left[(g(x))^p\right]' &= -qx^{1+1/q}\left(-\frac{1}{q}x^{-1/q-1}(\cos(\alpha\ln x))^{p/q} \right. \\
&\qquad \left. - \frac{\alpha p}{q}x^{-1/q-1}(\cos(\alpha\ln x))^{p/q-1}\sin(\alpha\ln x)\right) \\
&= \left(\cos(\alpha\ln x)\right)^{p/q-1}\big(\cos(\alpha\ln x)+\alpha p\sin(\alpha\ln x)\big).
\end{align*}
Thus, inequality \eqref{eqI3} is equivalent to
\begin{align*}
&\left(\frac{\cos(\alpha\ln x)+\alpha q\sin(\alpha\ln x)}{1+\alpha^2q^2} \right)^{p/q}\\
&\le \left(1+\frac{pq}{2}\alpha^2 \right)^{-1}\left(\cos(\alpha\ln x)\right)^{p/q-1} (\cos(\alpha\ln x)+\alpha p\sin(\alpha\ln x)),
\end{align*}
or, setting $y=\tan(\alpha\ln x) \in [0, 1/p]$,
\[
\left(\frac{1+\alpha qy}{1+\alpha ^{2}q^{2}}\right)^{p/q}\le \frac{1+\alpha py}{1+\frac{pq}{2}\alpha ^{2}}.
\]
Since $0 < p/q = p-1 < 1$, Bernoulli's inequality yields
\((1+\alpha qy)^{p/q}\le 1+\alpha py.\)
On the other hand, by Taylor's theorem for $(1+t)^{p/q}$ at $t = \alpha^2 q^2 \ge 0$, we have
\[
(1+\alpha ^{2}q^{2})^{p/q}\ge 1+\alpha ^{2}pq-\frac{(p-1)(2-p)}{2}\alpha ^{4}q^{4}\ge 1+\frac{pq}{2}\alpha ^{2}
\]
whenever $\alpha^2 q^2 \le \frac{1}{2-p}$. Combining these two estimates gives
\[
\left(\frac{1+\alpha qy}{1+\alpha ^{2}q^{2}}\right)^{p/q}=\frac{(1+\alpha qy)^{p/q}}{(1+\alpha ^{2}q^{2})^{p/q}}\le \frac{1+\alpha py}{1+\frac{pq}{2}\alpha ^{2}},
\]
which completes the proof.
\end{proof}

\begin{remark}
Substituting $\alpha = \frac{1}{\ln b}\arctan\frac{1}{p}$, inequality \eqref{eqI3} can be rewritten as
\begin{equation}\label{eqI31}
\left(\frac{\cos(\alpha\ln x)+\alpha q\sin(\alpha\ln x)}{1+\alpha^2q^2} \right)^{p/q}\le
-q\left(1+\frac{\tilde{c}_2}{\ln^2b} \right)^{-1}x^{1+1/q}\left(g^{p}(x) \right)',
\end{equation}
where $\tilde{c}_2 = \frac{pq}{2}\arctan^2\frac{1}{p}$.
\end{remark}

%==================================================================
\section{Proof of the lower bound in Theorem \ref{th1} for $1<p<2$}
%==================================================================

%\noindent\textbf{Step 2: Proof of the lower bound.}

\begin{proof}[Proof of the lower bound in Theorem \ref{th1} for $1<p<2$]
By a change of variables, it suffices to consider the interval $(1,b)$ with $b > 1$ and set $L = \ln b > 0$ and $q = \frac{p}{p-1}$. Consider the test function
\[
f^{*}(x)=x^{-1/p}(\alpha q\cos (\alpha \ln x)+\sin (\alpha \ln x))\quad \text{on}\quad (1,b).
\]
Note that $h(s) := \sin(\alpha s) + \alpha q \cos(\alpha s)$ is strictly positive on $[0,L)$: this is immediate for $\alpha s \in [0, \pi/2]$, while for $\alpha s \in (\pi/2, \alpha L)$ the function $h$ is strictly decreasing with $h(L) = 0$. Direct integration gives
\[
\int _{1}^{x}f^{*}(t)\,dt=qx^{1/q}\sin (\alpha \ln x).
\]
Substituting $x = e^s$ for $s \in (0,L)$ transforms the Rayleigh--Hardy quotient into
\begin{equation}\label{eq:quotient_p_less_2}
\frac{\int_1^b \left(\frac{1}{x}\int_1^x f^*(t)\,dt\right)^p dx}{\int_1^b [f^*(x)]^p\,dx} = q^p \frac{\int_0^L \sin^p(\alpha s)\,ds}{\int_0^L \big(\sin(\alpha s) + \alpha q \cos(\alpha s)\big)^p\,ds}.
\end{equation}
Since $\tan(\alpha L) = -\alpha q$ with $\alpha L \in (\pi/2, \pi)$, we have
\[
\alpha =\mathcal{O}(L^{-1})\quad \text{and}\quad \alpha L=\pi -\arctan (\alpha q)=\pi -\mathcal{O}(L^{-1})\quad \text{as}\quad L\rightarrow \infty ,
\]
which implies $\alpha = \frac{\pi}{L} + \mathcal{O}(L^{-2})$. Moreover, because $\sin(\alpha L) > 0$ on $(\pi/2, \pi)$, using
\[
\sin ^{2}(\alpha L)=\frac{\tan ^{2}(\alpha L)}{1+\tan ^{2}(\alpha L)}\quad \text{yields}\quad \sin (\alpha L)=\frac{\alpha q}{\sqrt{1+\alpha ^{2}q^{2}}}=\mathcal{O}(\alpha ).
\]
For the numerator, substituting $\theta = \alpha s$ and noting that
\[
\int _{\alpha L}^{\pi }\sin ^{p}\theta \,d\theta \le (\pi -\alpha L)\sin ^{p}(\alpha L)=\mathcal{O}(\alpha ^{p+1}),
\]
we obtain
\begin{equation}\label{eq:num_asymp}
I_{\mathrm{num}} := \int_0^L \sin^p(\alpha s)\,ds = \frac{1}{\alpha}\int_0^{\alpha L} \sin^p\theta\,d\theta = \frac{1}{\alpha}\left(B_p - \mathcal{O}(\alpha^{p+1})\right) \asymp L,
\end{equation}
where $B_p := \int_0^\pi \sin^p\theta\,d\theta > 0$.
For the denominator
\[
I_{\mathrm{den}}:=\int _{0}^{L}\big(\sin (\alpha s)+\alpha q\cos (\alpha s)\big)^{p}\,ds,
\]
fix a constant $K > \pi q$ and assume $L > 4K$. We split $[0,L]$ into the boundary layers $E_1 = [0,K] \cup [L-K, L]$ and the interior $E_2 = [K, L-K]$.

\smallskip

\emph{Boundary layers $E_1$:} For $s \in [0,K]$,
\[
0\le \sin (\alpha s)+\alpha q\cos (\alpha s)\le \alpha (K+q).
\]
For $s \in [L-K, L]$, recall that 
\[
h(s) = \sin(\alpha s) + \alpha q \cos(\alpha s) \ge 0 \quad\text{ with}\quad h(L) = 0.
\]
 Since 
 \[
 |h'(\xi)| = \alpha |\cos(\alpha \xi) - \alpha q \sin(\alpha \xi)| \le \alpha(1 + \alpha q)\quad\text{ for all}\quad \xi \in \mathbb{R},
 \]
  the mean value theorem yields
\[
0\le \sin (\alpha s)+\alpha q\cos (\alpha s)=|h(s)-h(L)|\le \alpha (1+\alpha q)(L-s)\le \alpha (1+\alpha q)K.
\]
Since $|E_1| = 2K$ is independent of $L$, it follows that
\begin{equation}\label{eq:boundary_est}
\int_{E_1} \big(\sin(\alpha s) + \alpha q \cos(\alpha s)\big)^p\,ds = \mathcal{O}(\alpha^p) = \mathcal{O}(L^{-p}).
\end{equation}

\smallskip

\emph{Interior $E_2$:} For $s \in [K, L-K]$ and sufficiently large $L$, we have $\alpha s \ge \alpha K$ and
\[
\pi -\alpha s\ge \pi -\alpha L+\alpha K=\arctan (\alpha q)+\alpha K>\alpha K.
\]
Using the Jordan inequality $\sin\theta \ge \frac{2}{\pi} \min\{\theta, \pi - \theta\}$ for $\theta \in [0,\pi]$, we obtain
\[
\sin (\alpha s)\ge \frac{2K}{\pi }\alpha >2\alpha q\ge 2\alpha q|\cos (\alpha s)|.
\]
Applying the second-order Taylor expansion to $(u + v)^p$ with $u = \sin(\alpha s)$ and $v = \alpha q\cos(\alpha s)$, we get
\[
(u+v)^{p}=u^{p}+pu^{p-1}v+\frac{p(p-1)}{2}\xi ^{p-2}v^{2},
\]
where $\xi$ lies between $u$ and $u+v$, so
\(\xi \ge u-|v|\ge \frac{1}{2}\sin (\alpha s)>0.\)
Since $1 < p < 2$, we have $p - 2 < 0$, which implies
\(\xi ^{p-2}\le 2^{2-p}\sin ^{p-2}(\alpha s).\)
Integrating over $E_2$ yields
\begin{align*}
\int_{E_2} (u+v)^p\,ds &\le \int_{E_2} \sin^p(\alpha s)\,ds + q \int_{E_2} \frac{d}{ds}\big(\sin^p(\alpha s)\big)\,ds \\
&\quad + 2^{1-p}p(p-1)\alpha^2 q^2 \int_{E_2} \sin^{p-2}(\alpha s)\cos^2(\alpha s)\,ds.
\end{align*}
Here
\[
\int _{E_{2}}\sin ^{p}(\alpha s)\,ds\le I_{\mathrm{num}},\quad \text{while\ since}\quad \alpha (L-K)=\pi -\mathcal{O}(\alpha ),
\]
the middle term satisfies
\[
q\big[\sin ^{p}(\alpha (L-K))-\sin ^{p}(\alpha K)\big]=\mathcal{O}(\alpha ^{p})=\mathcal{O}(L^{-p}).
\]
For the quadratic remainder term, substituting $\theta = \alpha s$ ($ds = d\theta/\alpha$) and noting that $p - 2 > -1$ ensures convergence of the improper integral
\[
\int _{0}^{\pi }\sin ^{p-2}\theta \cos ^{2}\theta \,d\theta =\frac{1}{p-1}B_{p}\quad \text{(via\ integration\ by\ parts)},
\]
we find
\begin{equation}\label{eq:interior_est}
\alpha^2 \int_{E_2} \sin^{p-2}(\alpha s)\cos^2(\alpha s)\,ds \le \alpha \int_0^\pi \sin^{p-2}\theta \cos^2\theta\,d\theta = \frac{\alpha}{p-1}B_p.
\end{equation}
Combining \eqref{eq:boundary_est} and \eqref{eq:interior_est} gives
\[
I_{\mathrm{den}}\le I_{\mathrm{num}}+C(p)\alpha +\mathcal{O}(L^{-p}).
\]
Dividing by $I_{\mathrm{num}} \asymp \alpha^{-1} \asymp L$ and noting that $\mathcal{O}(L^{-p-1}) = o(L^{-2})$ since $p > 1$, we arrive at
\[
\frac{I_{\mathrm{den}}}{I_{\mathrm{num}}}\le 1+C(p)\alpha ^{2}+\mathcal{O}(L^{-p-1})\le 1+\frac{\tilde{c}_{1}}{L^{2}}
\quad\text{for all}\quad L \ge L_1(p).
\]
Substituting this into \eqref{eq:quotient_p_less_2} and using
\[
(1+\tilde{c}_{1}L^{-2})^{-1}\ge 1-\tilde{c}_{1}L^{-2}
\]
gives
\[
d(1,b)\ge q^{p}\left(1-\frac{\tilde{c}_{1}}{\ln ^{2}b}\right)
\]
for $b \ge e^{L_1(p)}$. For $1 < b < e^{L_1(p)}$, the bound holds trivially by choosing
\[
c_{1}=\max \left \{\tilde{c}_{1},L_{1}(p)^{2}\right\}.
\]
Returning to the original interval $(a,b)$ via $b \mapsto b/a$ completes the proof.
\end{proof}

%==================================================================
\section{Limiting cases and further remarks}
%==================================================================

\begin{remark}[The Hilbert space case $p=2$]
For $p=2$, the sharp constant and an extremiser are known exactly from
Theorem~\ref{th01}:
\[
d(a,b)=\frac{4}{1+4\alpha^2},\qquad
\tan(\alpha L)+2\alpha=0,
\quad L=\ln(b/a),
\]
where $\alpha$ is the unique root in
$(\pi/(2L),\pi/L)$. In particular, the almost-extremal profile in
Theorem~\ref{th1}(iv) is, in this case, an exact extremiser (up to a
positive multiplicative constant). Indeed, its parameter equation and
profile reduce precisely to those in Theorem~\ref{th01}.

As $L\to\infty$, the root equation gives
$\alpha=\pi/L-2\pi/L^2+\mathcal{O}(L^{-3})$, and hence
\[
d(a,b)=4\left(1-\frac{4\pi^2}{L^2}
+\mathcal{O}(L^{-3})\right).
\]
Thus the coefficient of the leading relative $L^{-2}$ deficit is exactly
$4\pi^2$ when $p=2$.
\end{remark}

\begin{remark}[Dependence on the exponent]
All asymptotic statements in this paper are for a fixed exponent $p>1$.
The constants in the estimates are allowed to depend on $p$; in particular,
our arguments do not assert uniformity as $p\to1^+$ or across the transition
$p=2$. The explicit long-interval constant obtained here for $1<p<2$ is
$$ c_2^{<}(p)=\frac{pq}{2}\arctan^2(1/p).$$ For $p>2$, the
corresponding constant $c_2^{\geq}(p)$ is inherited from \cite{IG},
whereas at the endpoint we use the exact Hilbert-space result and set
$c_2^{\geq}(2)=\pi^2$. There is no requirement that the constants
$c_2^{<}(p)$ and $c_2^{\geq}(p)$ have matching limits at $p=2$.
\end{remark}

\begin{remark}[A sharper asymptotic problem]
For $1<p<2$, Theorem~\ref{th1} and Corollary~\ref{cor_all_p} show that
$ q^p-d(a,b)$ has exact order $L^{-2}$. They do not identify a limit of
$L^2(q^p-d(a,b))$, nor do they determine its value if that limit exists.
Finding a sharp expansion of the form
\[
d(a,b)=q^p\left(1-\frac{A(p)}{L^2}
+o(L^{-2})\right),\qquad L\to\infty,
\]
with an explicitly determined coefficient $A(p)$, remains a natural
problem. No such coefficient is claimed here for $1<p<2$.
\end{remark}

%==================================================================
\bibliographystyle{amsplain}

\end{document}